\documentclass[11pt,reqno]{amsart}
\usepackage[letterpaper,textwidth=6.25in,textheight=9in,centering]{geometry}
\usepackage[T1]{fontenc}
\usepackage{lmodern}
\usepackage{amsmath,amssymb,amsthm,mathtools}
\usepackage[expansion=false]{microtype}
\usepackage[hidelinks,bookmarksnumbered]{hyperref}
\hypersetup{pdftitle={Volume and the Euler characteristic of positively curved four-manifolds},
  pdfauthor={Yong Luo and Qi Wang},
  pdfsubject={Global Riemannian geometry and volume rigidity},
  pdfkeywords={Positive sectional curvature, four-manifolds, volume rigidity,
    Euler characteristic, Fubini-Study metric, Sobolev inequalities}}
\allowdisplaybreaks[1]
\newtheorem{theorem}{Theorem}[section]
\newtheorem{lemma}[theorem]{Lemma}
\newtheorem{proposition}[theorem]{Proposition}
\newtheorem{corollary}[theorem]{Corollary}
\numberwithin{equation}{section}
\DeclareMathOperator{\Sec}{sec}
\DeclareMathOperator{\Vol}{Vol}
\DeclareMathOperator{\diam}{diam}
\newcommand{\CP}{\mathbb{CP}^{2}}
\newcommand{\RP}{\mathbb{RP}^{4}}
\newcommand{\FS}{g_{\mathrm{FS}}}

\title[Volume rigidity in dimension four]
  {Volume and the Euler characteristic of\\ positively curved four-manifolds}
\author[Yong Luo]{Yong Luo}
\address[Yong Luo]{Mathematical Science Research Center,
  Chongqing University of Technology, Chongqing 400054, China}
\email{\href{mailto:yongluo-math@cqut.edu.cn}{yongluo-math@cqut.edu.cn}}

\author[Qi Wang]{Qi Wang\textsuperscript{*}}
\address[Qi Wang]{Mathematical Science Research Center,
  Chongqing University of Technology, Chongqing 400054, China}
\email{\href{mailto:qiwang@stu.cqut.edu.cn}{qiwang@stu.cqut.edu.cn}}
\thanks{\textsuperscript{*}\,\textit{Corresponding author}\enspace
  Qi Wang (\href{mailto:qiwang@stu.cqut.edu.cn}{qiwang@stu.cqut.edu.cn}).}

\date{}

\usepackage{etoolbox}
\makeatletter
\patchcmd{\@maketitle}{\topskip42\p@}{\topskip15\p@}{}{}
\patchcmd{\@setauthors}{\@topsep30\p@}{\@topsep20\p@}{}{}
\patchcmd{\abstract}{\leftmargin3pc}{\leftmargin0pc}{}{}
\makeatother

\begin{document}

\begin{abstract}
Let \((M,g)\) be a closed connected four-manifold with minimum
sectional curvature \(\kappa>0\). If \(M\) is diffeomorphic to neither \(S^4\)
nor \(\mathbb{RP}^4\), we prove that
\(\kappa^2\operatorname{Vol}_g(M)\le\pi^2\chi(M)/6\).
Equality holds if and only if \((M,\kappa g)\) is isometric to
\(\mathbb{CP}^2\) with the Fubini--Study metric of holomorphic sectional
curvature four. Orientability is not required.
\end{abstract}
\maketitle
\vspace{-1.9\baselineskip}

\section{Introduction}\label{sec:intro}

Recently, OpenAI claimed counterexamples to the smooth four-dimensional Poincar\'e
conjecture in two preprints. The nonabelian monopole approach~\cite{OAI-M} yields
infinitely many pairwise nondiffeomorphic exotic four-spheres and rules out metrics
of nonnegative scalar curvature on these spheres and hence also metrics of
nonnegative sectional curvature. The smooth topological obstructions obtained via
Khovanov homology and skein lasagna modules~\cite{OAI-K} do not directly yield
analogous curvature restrictions. In dimension seven, He, Liu, and Yau~\cite{HLY}
recently gave a construction of metrics of positive sectional curvature on every
smooth homotopy seven-sphere.

It is therefore natural to ask whether exotic four-spheres can admit metrics of
positive or nonnegative sectional curvature and, if so, what geometric constraints
such metrics must obey. We address the latter question in the case of
positive sectional curvature. For any closed connected Riemannian four-manifold
\((M,g)\) with \(\kappa=\min\Sec_g>0\), the universal cover is compact by the
Bonnet--Myers theorem. Applying Bishop's volume comparison theorem and Poincar\'e
duality on the universal cover, together with the multiplicativity of volume and
Euler characteristic under finite coverings, gives
\(\kappa^2\Vol_g(M)\le(4\pi^2/3)\chi(M)\), with equality if and only if \((M,\kappa
g)\) is isometric to the unit round \(S^4\) or \(\RP\).

If \(\Sec_g\ge1\) and \(M\) is not diffeomorphic to \(S^4\), the diameter sphere
theorem of Grove and Shiohama~\cite{GS} (see also~\cite[Theorem~2]{PZ}), combined
with Hatcher's theorem~\cite{Hatcher}, gives \(\diam_g M\le\pi/2\), and Bishop
comparison yields the hemisphere bound \(\Vol_g(M)\le4\pi^2/3\). Grove and
Petersen~\cite[Theorem~A(i)]{GP} proved that if \(\Sec_g\ge1\),
\(\operatorname{rad}_g M\le\pi/2\), and the volume is sufficiently close to
\(4\pi^2/3\), then \(M\) is homeomorphic to \(S^4\) or \(\RP\). Pro, Sill, and
Wilhelm~\cite[Main~Theorem]{PSW} subsequently strengthened this conclusion to
diffeomorphism.

In this paper, we show that excluding these two diffeomorphism types, namely
\(S^4\) and \(\RP\) with their standard smooth structures, lowers the optimal upper
bound for \(\kappa^2\Vol_g(M)/\chi(M)\) by a factor of eight, from \(4\pi^2/3\)
to \(\pi^2/6\).

\begin{theorem}\label{thm:main}
Let \((M,g)\) be a closed connected Riemannian four-manifold. Suppose that
\(\kappa=\min\Sec_g>0\) and that \(M\) is diffeomorphic to neither \(S^4\) nor
\(\RP\). Then
\begin{equation}\label{eq:main}
\kappa^2\Vol_g(M)\le \frac{\pi^2}{6}\chi(M).
\end{equation}
Equality holds if and only if \((M,\kappa g)\) is isometric to \((\CP,\FS)\), where
\(\FS\) denotes the Fubini--Study metric of holomorphic sectional curvature four.
\end{theorem}

As a direct consequence of Theorem~\ref{thm:main}, every smooth homotopy
four-sphere \((M,g)\) satisfying \(\Sec_g\ge1\) and
\(\Vol_g(M)\ge\pi^2/3=\Vol(S^4)/8\) is diffeomorphic to the standard \(S^4\)
(Corollary~\ref{cor:sphere}), where \(S^4\) carries the unit round metric.

\section{Curvature, diameter and the conformal obstruction}\label{sec:pre}

\subsection{Normalization and curvature conventions}

Let $(M,g_0)$ be a closed connected Riemannian four-manifold with
$\kappa=\min\Sec_{g_0}>0$. Set $g=\kappa g_0$. Then $\min\Sec_g=1$ and $V=\Vol_g(M)=\kappa^2\Vol_{g_0}(M)$. We use
$d\mu=V^{-1}dV_g$, write $\|\cdot\|_p$ for the norm in $L^p(\mu)$ and take
$\Delta=\operatorname{div}\nabla$.

We identify bivectors and two-forms using the metric. Our sign convention is
\[
\langle\mathcal R(X\wedge Y),Z\wedge T\rangle
=g\bigl(([\nabla_X,\nabla_Y]-\nabla_{[X,Y]})T,Z\bigr).
\]

Thus the unit sphere has $\mathcal R=I$. For a local orientation the Hodge star $\ast$
splits $\Lambda^2$ into its $\pm1$ eigenspaces $\Lambda^\pm$. With $R$ the scalar curvature
and $r=R/12$, the curvature decomposition~\cite[\S\S~2.2--2.3]{BKM} is
\begin{equation}\label{eq:b2.1}
\mathcal R=\begin{pmatrix}
rI+W^+ & C\\
C^\top & rI+W^-
\end{pmatrix},
\qquad
w=\max\{\lambda_{\max}(W^+),\lambda_{\max}(W^-)\}.
\end{equation}

The Weyl blocks are symmetric and trace free. The block $C$ represents the trace-free Ricci
tensor, so $C=0$ exactly when $\operatorname{Ric}=3rg$. Reversing orientation exchanges
$W^+$ and $W^-$ and transposes $C$. In particular $w$ is globally defined and locally
Lipschitz by the Rayleigh quotient.

With Hilbert--Schmidt norms, the Chern--Gauss--Bonnet formula~\cite[(2.9)--(2.10)]{BKM} reads
\begin{equation}\label{eq:b2.2}
\frac{8\pi^2\chi(M)}{V}=\int_M\mathcal E\,d\mu,\qquad
\mathcal E=6r^2+|W^+|^2+|W^-|^2-2|C|^2.
\end{equation}

For nonorientable $M$, apply the formula on the orientation cover, where both $\chi$ and
volume double. Multiplying the blocks in \eqref{eq:b2.1} gives a second expression that will
be used in Section~\ref{sec:point},
\begin{equation}\label{eq:b2.3}
\mathcal E=\operatorname{tr}\bigl((\ast\mathcal R)^2\bigr).
\end{equation}

Our aim is to prove $\int_M\mathcal E\,d\mu\ge48$ when $M$ is diffeomorphic to neither $S^4$ nor $\RP$.

\subsection{The model metrics}\label{sec:models}

The round metrics of curvature one on $S^4$ and $\RP$ have $\mathcal E=6$. For the
Fubini--Study metric consider the Hopf submersion from the unit $S^5$. Its vertical unit
field is $iz$. For orthonormal horizontal lifts $X,Y$, differentiating $\langle
Y,iz\rangle=0$ gives $\langle\nabla_XY,iz\rangle=-\langle iX,Y\rangle$. With $\Omega$ the
Kähler form, O'Neill's formula~\cite{ONeill} yields
\[
\Sec_{\mathrm{FS}}(X,Y)=1+3\Omega(X,Y)^2.
\]

Thus the minimum sectional curvature is $1$ and the holomorphic sectional curvature is $4$.
Minimizing spherical distance over the two fibers gives $d([z],[z'])=\arccos|\langle
z,z'\rangle_{\mathbb C}|$ for unit lifts, hence diameter $\pi/2$.

In the complex orientation $\ast\Omega=\Omega$ and $|\Omega|^2=2$. For a two-form $\eta$,
write $(\eta\otimes\eta)\xi=\langle\eta,\xi\rangle\eta$. We claim that
\begin{equation}\label{eq:b2.4}
\mathcal R_{\mathrm{FS}}=I-\ast+3\Omega\otimes\Omega .
\end{equation}

Indeed, $\langle\ast\xi,\xi\rangle=0$ for simple bivectors. Subtracting $\ast$ therefore
preserves sectional curvatures and imposes the first Bianchi identity, since
$\operatorname{tr}((I+3\Omega\otimes\Omega)\ast)=6=\operatorname{tr}(\ast^2)$~\cite[\S~2.2]{BKM}.
Sectional curvatures determine an algebraic curvature tensor by polarization. The two blocks
in \eqref{eq:b2.4} have spectra $(6,0,0)$ and $(2,2,2)$, so $r=2$, $C=W^-=0$ and
$\operatorname{spec}W^+=\{4,-2,-2\}$. Hence $\mathcal E=48$ and \eqref{eq:b2.2} gives
$\Vol_{\mathrm{FS}}(\CP)=\pi^2/2$ since $\chi(\CP)=3$.

\subsection{The diameter bound and the first eigenvalue}

\begin{lemma}\label{b:2.1}
If $\Sec_g\ge1$ and $M$ is not diffeomorphic to $S^4$, then $\diam_g M\le\pi/2$ and $V\le4\pi^2/3$.
\end{lemma}
\begin{proof}
If the diameter exceeds $\pi/2$, the Grove--Shiohama theorem~\cite{GS}, in the form
of~\cite[Theorem 2]{PZ}, gives $M=D^4\cup_\varphi D^4$ with
$\varphi\in\operatorname{Diff}(S^3)$. By Hatcher~\cite{Hatcher}, choose a smooth isotopy
$\varphi_s$ from an orthogonal map to $\varphi$, constant near both endpoints. The extension
$s\xi\mapsto s\varphi_s(\xi)$ is orthogonal near the origin and a product near the boundary.
It absorbs the gluing map, giving the standard $S^4$. Now $\operatorname{Ric}\ge3g$, so
Bishop comparison~\cite{Petersen} gives $V\le2\pi^2\int_0^{\pi/2}\sin^3 t\,dt=4\pi^2/3$ by
taking radii decreasing to $\pi/2$.
\end{proof}

Define
\begin{equation}\label{eq:b2.5}
q=r-\frac w2,\qquad L=-\frac12\Delta+q.
\end{equation}

The two smallest eigenvalues of $rI+W^\pm$ sum to $2r-\lambda_{\max}(W^\pm)$. Thus $2q$ is
the smaller of these sums, and $q>0$ is equivalent to positive isotropic
curvature~\cite[\S~3]{CZ}.

\begin{lemma}\label{b:2.2}
If $\Sec_g\ge1$ and $M$ is diffeomorphic to neither $S^4$ nor $\RP$, then
$\lambda_1(L)\le0$. A positive first eigenfunction $f$ with $\|f\|_4=1$ satisfies
\begin{equation}\label{eq:b2.6}
\frac12\|\nabla f\|_2^2+\int_M qf^2\,d\mu
=\lambda_1(L)\|f\|_2^2\le0.
\end{equation}
\end{lemma}
\begin{proof}
By Bonnet--Myers, $\pi_1(M)$ is finite. If $M$ admitted a metric of positive isotropic
curvature, Chen--Tang--Zhu~\cite[Main Theorem]{CTZ} would express it as a connected sum of
copies of $S^4$, $\RP$ and compact quotients of $S^3\times\mathbb R$ by free discrete groups
of isometries. Each such quotient has infinite fundamental group because its universal cover
is noncompact. By van Kampen~\cite[\S~1.2]{AT}, the group of the sum is a free product.
Hence no such quotient occurs, and at most one $\RP$ occurs. By the extension in
Lemma~\ref{b:2.1}, taking a connected sum with $S^4$ preserves the diffeomorphism type. Only
the two excluded possibilities remain.

For any smooth $h>0$, the scalar curvature transformation law and the conformal weight of
the Weyl operator give~\cite[\S\S~2--3]{CZ}
\begin{equation}\label{eq:b2.7}
q_{h^2g}=h^{-3}\left(-\tfrac12\Delta h+qh\right)=h^{-3}Lh .
\end{equation}

The Rayleigh principle gives a nonnegative first eigenfunction $f$, which is strictly
positive by Harnack's inequality. Since $q$ is locally Lipschitz, elliptic regularity gives
$f\in C^{2,\alpha}$ for each $0<\alpha<1$. If $\lambda_1(L)>0$, then $\min_M
Lf=\lambda_1(L)\min_M f>0$. A smooth positive $h$ sufficiently close to $f$ in $C^2$ would
still satisfy $Lh>0$. By \eqref{eq:b2.7} this would give a smooth metric of positive
isotropic curvature. This contradiction proves the sign, and integration by parts gives
\eqref{eq:b2.6}.
\end{proof}

\section{A pointwise estimate for the Euler integrand}\label{sec:point}

We keep the lower curvature bound $k$ explicit. The quantity $b=(k-q)_+$ measures how far
$q$ lies below its value on the space form of curvature $k$. Here $z_+=\max\{z,0\}$.

\begin{lemma}\label{b:3.1}
At any point where $\Sec_g\ge k>0$, let $u=r-k$ and $b=(k-q)_+=(w/2-u)_+$. Then $u\ge b$ and
\begin{equation}\label{eq:b3.1}
\mathcal E\ge 6k^2+12ku+30b^2
\ge 6k^2+12kb+30b^2.
\end{equation}

Equality between the first and last expressions in \eqref{eq:b3.1} holds exactly when $u=b$.
In that case, after choosing the orientation,
\begin{equation}\label{eq:b3.2}
C=0,\qquad W^-=0,\qquad \operatorname{spec}W^+=\{4b,-2b,-2b\}.
\end{equation}
\end{lemma}
\begin{proof}
Choose the orientation so that $w=\lambda_{\max}(W^+)$. Put $H=\mathcal R-kI$. By the
Finsler--Thorpe lemma~\cite[Lemma 2.3]{BKM}, nonnegativity of $H$ on simple bivectors gives
$t\in\mathbb R$ such that
\begin{equation}\label{eq:b3.3}
A=H+t\ast=
\begin{pmatrix}D_+&C\\ C^\top&D_-\end{pmatrix}\succeq0,
\qquad D_\pm=(u\pm t)I+W^\pm .
\end{equation}

The traces $3(u\pm t)$ give $u\ge|t|$. Also $u+t+w=\lambda_{\max}(D_+)\le3(u+t)$, whence
$t\ge w/2-u$ and $u\ge b$.

\par\smallskip\noindent\emph{A symmetric matrix.}\enspace By \eqref{eq:b2.3}, subtracting
$kI$ replaces $r$ by $u$ and leaves the other blocks unchanged. Thus the quantity still to
be bounded is $\operatorname{tr}((\ast H)^2)=\mathcal E-6k^2-12ku$. To express it as a
squared norm, set
\[
T=A^{1/2}\ast A^{1/2}-tI_6.
\]

The matrices $A^{1/2}\ast A^{1/2}$ and $\ast A$ have the same traces of the first two powers
by cyclicity. Subtracting $tI_6$ from both preserves these equalities and $\ast A-tI_6=\ast
H$. Since $\operatorname{tr}(\ast H)=0$ and $T$ is symmetric,
\begin{equation}\label{eq:b3.4}
\operatorname{tr}T=0,\qquad
|T|^2=\operatorname{tr}((\ast H)^2)=\mathcal E-6k^2-12ku.
\end{equation}

\par\smallskip\noindent\emph{The coefficient $30$.}\enspace Write $A^{1/2}=[X\ Y]$ in blocks
of three columns. Then $X^\top X=D_+$, $Y^\top Y=D_-$ and $T=XX^\top-YY^\top-tI_6$.
Evaluating the Rayleigh quotient of $T$ on a unit eigenvector for
$\lambda_{\max}(XX^\top)$ and using
$YY^\top\preceq(\operatorname{tr}D_-)I_6$ gives
\[
\begin{aligned}
\lambda_{\max}(T)&\ge\lambda_{\max}(D_+)-\operatorname{tr}D_- -t\\
&=w-2u+3t\ge5(w/2-u).
\end{aligned}
\]

Since $T$ has trace zero, its largest eigenvalue $\lambda$ is nonnegative, hence
$\lambda\ge5b$. The five other eigenvalues sum to $-\lambda$. Cauchy--Schwarz now gives
\[
|T|^2\ge\lambda^2+\lambda^2/5\ge(6/5)(5b)^2=30b^2 .
\]

Together with \eqref{eq:b3.4} this proves \eqref{eq:b3.1}.

\par\smallskip\noindent\emph{Equality.}\enspace The last two expressions in \eqref{eq:b3.1}
differ by $12k(u-b)$, so equality throughout requires $u=b$. Conversely, if $u=b>0$ then
$w=4b$ by definition. If $u=b=0$, then $b=(w/2)_+$ and $w\ge0$ again give $w=4b$.
Consequently $b=w/2-u\le t\le u=b$. The block $D_-$ is positive semidefinite with zero
trace, so $D_-=0$ and $Y=0$. Thus $W^-=0$ and $C=X^\top Y=0$. Since
$\lambda_{\max}(D_+)=6b=\operatorname{tr}D_+$, subtracting $2bI$ gives \eqref{eq:b3.2}.
Substitution in \eqref{eq:b2.2} proves equality.
\end{proof}

For $k=1$, the Fubini--Study metric has $u=b=1$ and $\mathcal E=48$, so the coefficient $30$
is sharp. More generally, $q\le0$ implies $b\ge1$ and hence $\mathcal E\ge48$. To pass to
the average we will use \eqref{eq:b2.6} and a Sobolev inequality with gradient coefficient
less than $5/12$.

\section{A Sobolev inequality under a diameter bound}\label{sec:sob}

On the unit four-sphere the normalized Sobolev inequality has gradient
coefficient $1/2$. If the normalized isoperimetric profile of $M$ is
bounded below by $\alpha I_4$, spherical rearrangement gives the coefficient
$1/(2\alpha^2)$. Positivity of the gradient term in \eqref{eq:b5.2} requires
$\alpha^2>6/5$.

Let $\nu$ be normalized volume on the unit $S^4$. Write $B(\theta)$ for the mass of a cap of
radius $\theta$ and $I_4(v)$ for the normalized boundary area of a cap of mass $v$. Set
\begin{equation}\label{eq:b4.1}
B(\theta)=\frac34\int_0^\theta\sin^3 t\,dt,\qquad
I_4(v)=B'(B^{-1}(v)),\qquad c=\frac{4\sqrt2}{5}.
\end{equation}

The interval $[\pi/4,3\pi/4]$ has mass $5\sqrt2/8=1/c$ before renormalization. At its
midpoint the normalized density is $cI_4(1/2)$.

For $\operatorname{Ric}_g\ge3g$ and $\diam_g M\le\pi/2$, the estimate of
B\'erard, Besson, and Gallot~\cite{BBG} gives the uniform factor
$c^{1/4}$, the inverse fourth root of this mass
(see~\cite[Theorem~4.1, (4-3)]{CMS} with $D=\pi/2$).
Lemma~\ref{b:4.2} improves this factor to
$c$, lowering the gradient coefficient from $1/(2\sqrt c)>5/12$ to
$1/(2c^2)=25/64<5/12$.

\begin{lemma}\label{b:4.1}
On $[a,b]\subset[0,\pi]$ with $0<b-a\le\pi/2$, normalize $\sin^3 t\,dt$ to a probability
measure. If the mass on one side of a cut is $v$, where $0<v<1$, the probability density at
the cut is at least $cI_4(v)$. Equality holds precisely for $a=\pi/4$, $b=3\pi/4$ and
$v=1/2$.
\end{lemma}
\begin{proof}
Put $A=B(a)$ and $\lambda=B(b)-A$. At the cut with mass $v$ to its left, the density is
$J_{a,b}(v)=I_4(A+\lambda v)/\lambda$. The other cut has mass $1-v$ to its left, and
$I_4(1-v)=I_4(v)$.

\par\smallskip\noindent\emph{Reduction to intervals of length $\pi/2$.}\enspace The function
$I_4^{4/3}$ is concave, since its derivative at $B(\theta)$ is $4(3/4)^{1/3}\cos\theta$. For
nested intervals $[a,b]\subset[a_0,b_0]$, let $A_0,\lambda_0$ denote the corresponding
quantities and put $r_0=\lambda/\lambda_0$. For $r_0<1$, inclusion gives
$t_0=(A-r_0A_0)/(1-r_0)\in[A_0,A_0+\lambda_0]$, so $A+\lambda
v=r_0(A_0+\lambda_0v)+(1-r_0)t_0$. Thus $I_4(A+\lambda v)^{4/3}\ge r_0
I_4(A_0+\lambda_0v)^{4/3}$, which gives
\begin{equation}\label{eq:b4.2}
J_{a,b}(v)\ge r_0^{-1/4}J_{a_0,b_0}(v).
\end{equation}

Taking $[a_0,b_0]=[0,\pi]$ gives $J_{a,b}/I_4\ge\lambda^{-1/4}$. By \eqref{eq:b4.2}, proper
enlargement strictly decreases the ratio. Enlarging to length $\pi/2$ and reflecting if
necessary, we may assume $b=a+\pi/2$ and $0\le a\le\pi/4$.

\par\smallskip\noindent\emph{Mass coordinates.}\enspace Set $s=\sin(2a)$ and $P(z)=3z-z^3$.
The cosines of the cuts on the full and restricted intervals are
\[
T=\cos\bigl(B^{-1}(v)\bigr),\qquad
X=\cos\bigl(B^{-1}(A+\lambda v)\bigr).
\]

Since $4B(\theta)=2-P(\cos\theta)$, we have $4\lambda=P(\cos a)+P(\sin a)$. Put $2p=P(\cos
a)-P(\sin a)$. Using $\cos a\pm\sin a=\sqrt{1\pm s}$ gives
\begin{equation}\label{eq:b4.3}
P(X)=p+\lambda P(T),\qquad
p=\frac{(4-s)\sqrt{1-s}}4,\qquad
\lambda=\frac{(4+s)\sqrt{1+s}}8 .
\end{equation}

For $0\le s\le1$ and $|T|<1$, consider
\begin{equation}\label{eq:b4.4}
\rho(s,T)=\frac{J_{a,b}(v)}{I_4(v)}
=\frac1\lambda\left(\frac{1-X^2}{1-T^2}\right)^{3/2}.
\end{equation}

As $s\to0$, $\lambda\to1/2$, so \eqref{eq:b4.2} gives $\liminf\rho\ge2^{1/4}>c$ uniformly in
$T$. For $s\ge\varepsilon>0$ the interval stays away from both poles, so
$\rho\to\infty$ as $|T|\to1$. At $s=1$, \eqref{eq:b4.3} gives $p=0$ and $\lambda=1/c$. Since
$P$ is odd and strictly increasing on $[-1,1]$, $|X|\le|T|$, so $\rho\ge c$ with equality
only at $T=0$.

Thus $\{\rho\le c\}$ is compact and meets the boundary only at $(1,0)$, where $\rho=c$.

\par\smallskip\noindent\emph{Interior critical points.}\enspace We compute the value of
$\rho$ at a critical point without solving for the cuts. Since $|X|<1$, \eqref{eq:b4.3}
defines $X$ smoothly and gives
\[
X_T=\lambda\frac{1-T^2}{1-X^2},\qquad
X_s=\frac{p'+\lambda'P(T)}{3(1-X^2)}.
\]

Here $p'=-3(2-s)/(8\sqrt{1-s})$ and $\lambda'=3(2+s)/(16\sqrt{1+s})$. Set $U(z)=(1-z^2)^2$.
At a critical point the $T$- and $s$-derivatives of $\log\rho$ vanish, giving
\begin{equation}\label{eq:b4.5}
\frac{X}{U(X)}=\frac{T}{\lambda U(T)},\qquad
\frac{X}{U(X)}\bigl(p'+\lambda'P(T)\bigr)=-\frac{\lambda'}{\lambda}.
\end{equation}

Since $\lambda'>0$, neither $X$ nor $T$ vanishes. The first relation gives $U(X)/X=\lambda
U(T)/T$. Substitution in the second gives $P(T)+U(T)/T=-p'/\lambda'$. Adding the first
relation in this new form to \eqref{eq:b4.3} now eliminates both cubics. With
$\ell(z)=P(z)+U(z)/z=z+1/z$, we obtain
\begin{equation}\label{eq:b4.6}
\begin{aligned}
\ell(T)&=-p'/\lambda'
=\frac{2(2-s)\sqrt{1+s}}{(2+s)\sqrt{1-s}},\\
\ell(X)&=p+\lambda \ell(T)
=\frac{8-3s^2}{2(2+s)\sqrt{1-s}} .
\end{aligned}
\end{equation}

Write $D(z)=\ell(z)^2-4=U(z)/z^2$. Squaring \eqref{eq:b4.6} and subtracting four gives
\[
\bigl(D(T),D(X)\bigr)
=\frac{s^3}{4(1-s)(2+s)^2}\,(32,16+9s).
\]

We have $XD(X)=\lambda TD(T)$ by \eqref{eq:b4.5}. Consequently
\[
\frac{U(X)}{U(T)}
=\frac{X^2D(X)}{T^2D(T)}
=\lambda^2\frac{D(T)}{D(X)}.
\]

Substituting in \eqref{eq:b4.4} gives
\begin{equation}\label{eq:b4.7}
\rho^2=\lambda\left(\frac{D(T)}{D(X)}\right)^{3/2}
=\lambda\left(\frac{32}{16+9s}\right)^{3/2}
=:H(s).
\end{equation}

The logarithmic derivative is
\[
\frac{H'}H=\frac1{4+s}+\frac1{2(1+s)}-\frac{27}{2(16+9s)}
=-\frac{3(11s+4)}{2(1+s)(4+s)(16+9s)}<0 .
\]

Thus at any interior critical point $\rho^2=H(s)>H(1)=32/25=c^2$. Together with the boundary
estimates this proves the assertion, including uniqueness of the equality case.
\end{proof}

\begin{lemma}\label{b:4.2}
Let $(M,g)$ be a closed connected Riemannian four-manifold with $\operatorname{Ric}_g\ge3g$
and $\diam_g M\le\pi/2$. Write $V=\Vol_g(M)$ and $d\mu=dV_g/V$. Every open set $U\subset M$
with smooth boundary satisfies
\begin{equation}\label{eq:b4.8}
\frac{\Vol_{3,g}(\partial U)}{V}
\ge cI_4(\mu(U)).
\end{equation}
\end{lemma}
\begin{proof}
Let $d=\diam_g M$ and $v=\mu(U)$. Since $I_4(0)=I_4(1)=0$, assume $0<v<1$.
The Ricci bound gives the
$\operatorname{RCD}^*(3,4)$ condition on $(M,g,\mu)$ without an orientation assumption.
Apply Cavalletti--Mondino~\cite[Theorem~1.2 and \S~2.5, Case~1]{CM}
on $M$ itself. Since $d\le\pi/2<\pi$ and
$\sqrt{3/(4-1)}=1$, the model intervals in Milman's comparison~\cite[Corollary~1.4]{Milman}
have length $d$ and density proportional to $\sin^3 t$. This density is log-concave, so
Bobkov's theorem~\cite[Proposition 2.1]{Bobkov} reduces their profiles to the two end cuts.
Lemma~\ref{b:4.1} therefore bounds the outer Minkowski content by
\[
\mu^+(U)\ge
\inf_{0\le a\le\pi-d}
\min\{J_{a,a+d}(v),J_{a,a+d}(1-v)\}
\ge cI_4(v).
\]

For $U_t=\{x:d_g(x,U)<t\}$, we have $\mu^+(U)=\liminf_{t\downarrow0}(\mu(U_t)-\mu(U))/t$.
The exterior normal collar has Jacobian $1+O(t)$ at distance $t$, so this equals
$\Vol_{3,g}(\partial U)/V$.
\end{proof}

Let $C_v$ be the cap of mass $v$ about a fixed pole on $S^4$. The spherical
decreasing rearrangement $f^*$ satisfies $\{f^*>t\}=C_{\mu(f>t)}$ up to null sets
for all $t\in\mathbb R$.

\begin{proposition}\label{b:4.3}
Let $(M,g)$ satisfy the hypotheses of Lemma~\ref{b:4.2}. For each real
$f\in H^1(M)$, we have $f^*\in H^1(S^4)$ and
\begin{subequations}\label{eq:b4.9}
\begin{align}
\|\nabla f^*\|_{L^2(\nu)}^2&\le\tfrac{25}{32}\|\nabla f\|_2^2,\label{eq:rearr}\\
\|f\|_4^2&\le\|f\|_2^2+\tfrac{25}{64}\|\nabla f\|_2^2.\label{eq:sob}
\end{align}
\end{subequations}
\end{proposition}
\begin{proof}
First take $f$ smooth and nonconstant. Set $m=\min f$, $m'=\max f$ and $F(t)=\mu(f>t)$.
By Sard's theorem~\cite{Sard} the open set $\mathcal T$ of regular values in $(m,m')$
has full measure there. For $t\in\mathcal T$ let $d\sigma_t=V^{-1}dA_t$ and
$K(t)=\int_{f=t}|\nabla f|\,d\sigma_t$. By coarea,
\[
-F'(t)=\int_{f=t}|\nabla f|^{-1}\,d\sigma_t,\qquad
\int_{\mathcal T}K(t)\,dt\le\|\nabla f\|_2^2 .
\]

The first identity holds on each component of $\mathcal T$. Applying
\eqref{eq:b4.8} to $\{f>t\}$ and Cauchy--Schwarz on its boundary gives
\begin{equation}\label{eq:b4.10}
c^2 I_4(F(t))^2\le\left(\int_{f=t}d\sigma_t\right)^2
\le (-F'(t))K(t).
\end{equation}

Each regular level in this range is nonempty by connectedness, so $F'<0$ on $\mathcal T$.
Its components have disjoint images by monotonicity. Changing variables on each
component gives, for every nonnegative Borel function $\psi$,
\begin{equation}\label{eq:b4.11}
\int_{\mathcal T}\psi(F(t))(-F'(t))\,dt
=\int_{F(\mathcal T)}\psi(v)\,dv
\le\int_0^1\psi(v)\,dv.
\end{equation}

This allows jumps of $F$ at levels of positive volume.

For a smooth vector field $Z$ on $S^4$, let $h(v)$ be the average of $|Z|$ on
$\partial C_v$. Polar integration and
Jensen's inequality give $\int_0^1h(v)^2\,dv\le\|Z\|_{L^2(\nu)}^2$.
Writing $f^*=m+\int_m^{m'}\mathbf 1_{C_{F(t)}}\,dt$, we apply the divergence
theorem on the caps, \eqref{eq:b4.10} and \eqref{eq:b4.11} with $\psi=h^2$ to get
\begin{equation}\label{eq:b4.12}
\begin{aligned}
\left|\int_{S^4}f^*\operatorname{div}Z\,d\nu\right|
&\le\int_{\mathcal T} I_4(F(t))h(F(t))\,dt\\
&\le c^{-1}\left(\int_{\mathcal T}K(t)\,dt\right)^{1/2}
\left(\int_{\mathcal T}h(F(t))^2(-F'(t))\,dt\right)^{1/2}\\
&\le c^{-1}\|\nabla f\|_2\|Z\|_{L^2(\nu)}.
\end{aligned}
\end{equation}

The bound also holds for constants. For $u,w\in L^1(\mu)$, nesting of the caps
and integration of the symmetric differences of superlevel sets give
\[
\|u^*-w^*\|_{L^1(\nu)}
=\int_{\mathbb R}|\mu(u>t)-\mu(w>t)|\,dt\le\|u-w\|_1.
\]
For $f_j\to f$ in $H^1(M)$ with $f_j$ smooth, $f_j^*\to f^*$ in $L^1(\nu)$.
Since $\operatorname{div}Z$ is bounded, the estimate in \eqref{eq:b4.12} passes to the limit.
Equidistribution gives $f^*\in L^2(\nu)$. Hence $L^2$ duality gives
$f^*\in H^1(S^4)$ and \eqref{eq:rearr}, since $c^{-2}=25/32$.
Beckner's sphere inequality~\cite{Beckner} gives
\[
\|f\|_4^2=\|f^*\|_{L^4(\nu)}^2
\le\|f^*\|_{L^2(\nu)}^2+\tfrac12\|\nabla f^*\|_{L^2(\nu)}^2
\le\|f\|_2^2+\tfrac{25}{64}\|\nabla f\|_2^2. \qedhere
\]
\end{proof}

Milman's sharpness theorem for the model profile~\cite[Theorem~1.5]{Milman}
allows geodesically convex domains. For the uniform comparison with $I_4$,
closed manifolds suffice.

\begin{proposition}[Sharpness]\label{b:4.4}
The factor $4\sqrt2/5$ in \eqref{eq:b4.8} cannot be increased and the coefficient
$25/32$ in \eqref{eq:rearr} cannot be decreased, even for smooth metrics on $S^4$
with $\Sec_g\ge1$ and $\diam_g S^4=\pi/2$. For \eqref{eq:b4.8} it suffices to
consider domains of half the total volume.
\end{proposition}
\begin{proof}
Let $U$ be a smooth domain of mass $v_0\in(0,1)$ and $s$ the signed distance
to $\partial U$, negative in $U$. Set $v(t)=\mu(s<t)$, so $v(0)=v_0$.
In a normal collar $|\nabla s|=1$, hence for $t$ near zero
\[
P(v(t)):=v'(t)=\frac{\Vol_{3,g}(\{s=t\})}{V}>0.
\]
For small $\delta>0$ take a smooth nonconstant nonincreasing function $\phi_\delta$
on $[0,1]$ whose derivative is supported in $|v-v_0|<\delta$.
Set $f_\delta=\phi_\delta(v(s))$ in the collar and extend by the corresponding
constants on the two sides. Then $f_\delta$ is smooth. Since $\phi_\delta$ is
nonincreasing, $f_\delta^*(\theta)=\phi_\delta(B(\theta))$, where $\theta$ is distance
from the pole. In the transition region $|\nabla v(s)|=P(v(s))$ and
$B'(\theta)=\nobreak I_4(B(\theta))$. Changing variables to $v$ on each space gives
\[
\frac{\|\nabla f_\delta^*\|_{L^2(\nu)}^2}{\|\nabla f_\delta\|_2^2}
=\frac{\displaystyle\int_{v_0-\delta}^{v_0+\delta}
       I_4(v)^2|\phi_\delta'(v)|^2\,dv}
       {\displaystyle\int_{v_0-\delta}^{v_0+\delta}
       P(v)^2|\phi_\delta'(v)|^2\,dv}
\longrightarrow\frac{I_4(v_0)^2}{P(v_0)^2}
\quad(\delta\downarrow0),
\]
by continuity and positivity of the weights at $v_0$.
Thus a coefficient $K>0$ in \eqref{eq:rearr} implies
$P(v_0)\ge K^{-1/2}I_4(v_0)$ for every smooth domain.
The converse follows from the proof of Proposition~\ref{b:4.3}.

To prove sharpness in \eqref{eq:b4.8}, we adapt the rotationally symmetric
examples of Andrews and Clutterbuck~\cite[\S~5]{AC} for the first eigenvalue.
We choose the caps to keep $\Sec\ge1$ and the diameter equal to $\pi/2$.

Set $L=\pi/4$ and $y(r)=\cos(L-r)$ on $[0,L]$. For $0<\varepsilon<L$ choose a
smooth nonincreasing function $\psi$ equal to $1$ on $[0,\varepsilon/2]$
and to $0$ on $[\varepsilon,L]$. Put
\[
a(r)=y(0)y(r)\int_0^r\frac{\psi(t)}{y(t)^2}\,dt .
\]
Since $y''+y=0$, differentiation gives
\[
a(0)=0,\qquad a'(0)=1,\qquad a''+a=\frac{y(0)}{y}\psi'\le0.
\]
Thus $a=\sin r$ near $0$, while $a=a(L)y$ on $[\varepsilon,L]$. Reflect $a$ evenly across
$L$. The two formulas give a smooth metric
$g_\varepsilon=dr^2+a(r)^2g_{S^3}$ on $S^4$, with the unit round metric on
the fiber and the two end fibers collapsed to points.

On $[0,L]$ the integral formula gives $a'\ge0$, so
$((a')^2+a^2)'=2a'(a''+a)\le0$. By reflection $(a')^2+a^2\le1$ throughout.
The curvature operator has eigenvalues $-a''/a$ and $(1-(a')^2)/a^2$ away
from the poles, both at least $1$. Hence $\Sec_{g_\varepsilon}\ge1$ everywhere.
The radial coordinate is $1$-Lipschitz, so the poles are distance $2L$ apart.
Joining points of radii $r_1,r_2$ through either pole bounds their distance by
$\min\{r_1+r_2,4L-r_1-r_2\}\le2L$. Thus the diameter is $\pi/2$.

The equator bounds a domain of mass $1/2$. For every fixed $0<r\le L$,
$a(r)/a(L)=\cos(L-r)$ once $\varepsilon<r$, and the ratio is bounded by $1$.
Hence the normalized equatorial area satisfies
\[
\frac{\Vol_{3,g_\varepsilon}(\{r=L\})}{\Vol_{g_\varepsilon}(S^4)}=
\left(2\int_0^L\left(\frac{a(r)}{a(L)}\right)^3dr\right)^{-1}
\longrightarrow\left(2\int_0^L\cos^3 t\,dt\right)^{-1}
\]
by dominated convergence as $\varepsilon\downarrow0$. The limit is
$3\sqrt2/5=cI_4(1/2)$, so $K\ge c^{-2}=25/32$.
\end{proof}

\section{The volume bound and rigidity}\label{sec:proof}

\subsection{The integral estimate}

Suppose $M$ is diffeomorphic to neither $S^4$ nor $\RP$. Work with $g=\kappa g_0$ and take
the positive first eigenfunction $f$ of Lemma~\ref{b:2.2}, normalized by $\|f\|_4=1$. Set
$u=r-1$, $b=(1-q)_+$ and $G=\|\nabla f\|_2^2$. For the Fubini--Study metric, $q=0$ and
$f=1$, hence $b=f^2=1$. This suggests setting
\begin{equation}\label{eq:b5.1}
h=b-1,\qquad \phi=f^2-1 .
\end{equation}

\begin{proposition}\label{b:5.1}
Suppose $\|f\|_4^2\le\|f\|_2^2+A G$. Then
\begin{equation}\label{eq:b5.2}
\begin{aligned}
\frac{8\pi^2\chi(M)}{V}-48
\ \ge\ &12\int_M(u-b)\,d\mu
+30\left\|h-\tfrac65\phi\right\|_2^2\\
&+36\left(1-\tfrac{12}{5}A\right)G .
\end{aligned}
\end{equation}
\end{proposition}
\begin{proof}
The pointwise estimate \eqref{eq:b3.1} at $k=1$ gives
\begin{equation}\label{eq:b5.3}
\mathcal E-48\ge 12(u-b)+30h^2+72h .
\end{equation}

The spectral inequality controls the integral of $h$ against $f^2$. Indeed $h\ge-q$, so
\eqref{eq:b2.6} gives $\int_M hf^2\,d\mu\ge G/2$. To remove the weight, we use
\begin{equation}\label{eq:b5.4}
\|\phi\|_2^2=\|f\|_4^4-2\|f\|_2^2+1
=2(1-\|f\|_2^2)\le2A G .
\end{equation}

Use $h=hf^2-h\phi$ in the linear term of \eqref{eq:b5.3}. With $\langle\cdot,\cdot\rangle_2$
the $L^2(\mu)$ inner product, completing the square gives
\[
\begin{aligned}
30\|h\|_2^2+72\int_M h\,d\mu
&\ge30\|h\|_2^2-72\langle h,\phi\rangle_2+36G\\
&=30\left\|h-\tfrac65\phi\right\|_2^2
+36G-\tfrac{216}{5}\|\phi\|_2^2 .
\end{aligned}
\]

Integrate \eqref{eq:b5.3} and use \eqref{eq:b2.2} and \eqref{eq:b5.4} to obtain \eqref{eq:b5.2}.
\end{proof}

Lemma~\ref{b:2.1} and $\operatorname{Ric}_g\ge3g$ allow us to take $A=25/64$ by
Proposition~\ref{b:4.3}. Then
\[
36\left(1-\tfrac{12}{5}A\right)=72\left(\tfrac12-\tfrac65 A\right)=\frac94>0 .
\]

Since $u\ge b$, \eqref{eq:b5.2} gives $8\pi^2\chi(M)/V\ge48$. Restoring the original scale
gives \eqref{eq:main} for $g_0$,
\begin{equation}\label{eq:b5.5}
\kappa^2\Vol_{g_0}(M)\le\frac{\pi^2}{6}\chi(M).
\end{equation}

If equality holds, $G=0$. Connectedness, positivity and normalization give $f\equiv1$, hence
$\phi=0$. The square in \eqref{eq:b5.2} now gives $h=0$. Since $u-b$ is continuous and
nonnegative with integral zero,
\begin{equation}\label{eq:b5.6}
f\equiv1,\qquad u=b\equiv1.
\end{equation}

\subsection{Rigidity}

\begin{proposition}\label{b:5.2}
Equality holds in \eqref{eq:b5.5} if and only if $(M,\kappa g_0)$ is isometric to $(\CP,\FS)$.
\end{proposition}
\begin{proof}
By \eqref{eq:b5.6} and Lemma~\ref{b:3.1}, $r=2$, $C=0$, and at each point one can choose an orientation with
\begin{equation}\label{eq:b5.7}
\operatorname{Ric}_g=6g,\qquad W^-=0,\qquad
\operatorname{spec}W^+=\{4,-2,-2\}.
\end{equation}

\par\smallskip\noindent\emph{Orientation.}\enspace For any local orientation the continuous
function $|W^+|^2-|W^-|^2$ takes values in $\{24,-24\}$. Its sign is constant on connected
charts and changes under orientation reversal. Choosing the positive sign gives compatible
orientations and hence a global orientation. Synge's theorem~\cite{Synge} now gives simple
connectivity.

\par\smallskip\noindent\emph{Parallel curvature.}\enspace The operator $(W^++2I)/6$ on
$\Lambda^+$ is a smooth orthogonal projection of rank one. Choose a local section $\omega$
of its image with $|\omega|^2=2$. The projection is $\tfrac12\omega\otimes\omega$. Hence
\eqref{eq:b2.1} gives
\begin{equation}\label{eq:b5.8}
\mathcal R=I-\ast+3\omega\otimes\omega .
\end{equation}

This expression is unchanged under $\omega\mapsto-\omega$. Put $JX=\omega(X,\cdot)^\sharp$.
Since $\omega$ is self-dual, $\omega\wedge\omega=2\,dV_g$ and $J$ is invertible.

The contracted second Bianchi identity and \eqref{eq:b5.7} give $\operatorname{div}\mathcal
R=0$. In an orthonormal frame, $\sum_i\omega(e_i,X)e_i=-JX$. Taking the divergence in the
first slot of \eqref{eq:b5.8} and using $\nabla\ast=0$ gives
\begin{equation}\label{eq:b5.9}
0=\left(\sum_i(\nabla_{e_i}\omega)(e_i,X)\right)\omega-\nabla_{JX}\omega.
\end{equation}

The derivative $\nabla_{JX}\omega$ is orthogonal to $\omega$ because $|\omega|$ is constant.
Projecting \eqref{eq:b5.9} onto $\omega^\perp$ gives $\nabla_{JX}\omega=0$ for all $X$. Thus
$\nabla\omega=0$ locally and $\nabla\mathcal R=0$ globally.

\par\smallskip\noindent\emph{Global isometry.}\enspace At one point choose an oriented
orthonormal coframe with $\omega=e^1\wedge e^2+e^3\wedge e^4$, possible by self-duality and
normalization. Matching it to a coframe adapted to $\Omega$ identifies the curvature tensors
by \eqref{eq:b2.4} and \eqref{eq:b5.8}. Both spaces are locally symmetric, since $\Omega$ is
parallel on the model. Cartan's theorem~\cite[Theorem B.5]{Ballmann} extends the tangent
isometry to a local isometry $M\to\CP$, as the source is simply connected and the target
complete. The image is open and compact, hence the whole target. The map is a covering by
properness and an isometry because $\CP$ is simply connected.

Conversely, Section~\ref{sec:models} gives equality for $\FS$, hence for every constant rescaling.
\end{proof}

\subsection{Consequences}

\begin{corollary}\label{cor:volume-diameter}
Let \(g\) be a Riemannian metric on \(\CP\) with \(\Sec_g\ge1\).
Then \(\Vol_g(\CP)\le\pi^2/2\), with equality if and only if
\(\diam_g\CP=\pi/2\).
\end{corollary}
\begin{proof}
Let \(\kappa=\min\Sec_g\ge1\). Since \(\chi(\CP)=3\), Theorem~\ref{thm:main}
gives \(\kappa^2\Vol_g(\CP)\le\pi^2/2\), hence \(\Vol_g(\CP)\le\pi^2/2\).
If \(\Vol_g(\CP)=\pi^2/2\), then \(\kappa=1\) and equality holds
in~\eqref{eq:main}. Thus \(g\) is isometric to \(\FS\), whose diameter
is \(\pi/2\) by Section~\ref{sec:models}. Conversely, if
\(\diam_g\CP=\pi/2\), then \(g\) is isometric to \(\FS\)
by~\cite{GS,GG}, so \(\Vol_g(\CP)=\pi^2/2\).
\end{proof}

\begin{corollary}\label{cor:sphere}
Let \((M,g)\) be a closed connected Riemannian four-manifold with
\(\Sec_g\ge1\). If \(\Vol_g(M)>\pi^2\chi(M)/6\), then \(M\) is
diffeomorphic to \(S^4\) or \(\RP\). The same conclusion holds at
equality if \(\chi(M)\ne3\). In particular, if \(M\) is a homotopy
four-sphere and \(\Vol_g(M)\ge\pi^2/3\), then \(M\) is diffeomorphic
to \(S^4\).
\end{corollary}
\begin{proof}
Let \(\kappa=\min\Sec_g\ge1\). If \(M\) is diffeomorphic to neither
\(S^4\) nor \(\RP\), Theorem~\ref{thm:main} gives
\(\Vol_g(M)\le\kappa^2\Vol_g(M)\le\pi^2\chi(M)/6\).
Equality throughout implies that \(M\) is diffeomorphic to \(\CP\),
so \(\chi(M)=3\). For a homotopy four-sphere, \(\chi(M)=2\) gives the
threshold \(\pi^2/3=\Vol(S^4)/8\) and excludes \(\RP\), since \(\chi(\RP)=1\).
\end{proof}

\par\medskip\noindent\textbf{Two products.}\enspace If $\Sec_g\ge1$, then
\[
\Vol_g(S^2\times S^2)<\frac{2\pi^2}{3},\qquad
\Vol_g(S^2\times\mathbb{RP}^2)<\frac{\pi^2}{3}.
\]

The first inequality follows from $\chi(S^2\times S^2)=4$ and the equality case of
\eqref{eq:b5.5}. For the second, lift the metric to the double cover $S^2\times S^2$. For
constructions of positively curved metrics on these manifolds, see the
preprints~\cite{BH,FW,LLZ}.

\bigskip
\noindent\textbf{Acknowledgments.} This work is partially supported by the National Natural
Science Foundation of China (Grant Nos. 12671062, 12571055).

\medskip
\noindent\textbf{AI use disclosure.} {\small The authors gradually guided ChatGPT (OpenAI) to
obtain the main conclusions of this paper and the initial proofs, and then guided ChatGPT
to simplify and revise the proofs to their current form. We also used it as an aid in the
final editing and writing of the article. The authors take responsibility for the
correctness and content of the article.\par}

\end{document}